\documentclass[11pt]{amsart}
\usepackage[a4paper,hmargin=24mm,vmargin=20mm]{geometry}
\usepackage{amsmath,amssymb,amsthm}
\usepackage{booktabs}
\usepackage[hidelinks]{hyperref}
\hypersetup{pdftitle={A uniform bound for the real linear dimension of Seifert manifold groups},pdfauthor={Qilong Guo}}
\numberwithin{equation}{section}
\newtheorem{theorem}{Theorem}
\newtheorem{corollary}[theorem]{Corollary}
\newtheorem{lemma}[theorem]{Lemma}
\newtheorem{proposition}[theorem]{Proposition}
\title[Linear dimension of Seifert manifold groups]{A uniform bound for the real linear dimension\\ of Seifert manifold groups}
\author{Qilong Guo}
\date{}
\newcommand{\displayspacing}[1]{%
  \setlength{\abovedisplayskip}{#1pt plus 1pt minus 2pt}%
  \setlength{\belowdisplayskip}{#1pt plus 1pt minus 2pt}%
  \setlength{\belowdisplayshortskip}{#1pt plus 1pt minus 2pt}}
\begin{document}

\begin{abstract}
Let $M$ be a compact connected Seifert fibered $3$-manifold. We prove that $\pi_1(M)$ embeds in $\mathrm{GL}_{10}(\mathbb R)$ and, if $M$ is nonorientable, in $\mathrm{GL}_5(\mathbb R)$.
\end{abstract}
\maketitle

\section{Introduction}

The \emph{real linear dimension} of a group $G$, denoted by $\operatorname{ldim}_{\mathbb R}G$, is the least integer $n\ge1$ for which $G$ embeds in $\mathrm{GL}_n(\mathbb R)$. If no such $n$ exists, we set $\operatorname{ldim}_{\mathbb R}G=\infty$. For a complete hyperbolic $3$-manifold $M$, the holonomy representation embeds $\pi_1(M)$ in $\mathrm O^+(3,1)\subset\mathrm{GL}_4(\mathbb R)$. Thurston~\cite[\mbox{Problem~3.33(A)}]{Kirby} asked whether every finitely generated $3$-manifold group admits a faithful representation in $\mathrm{GL}_4(\mathbb R)$. Button~\cite{Button} answered this question in the negative by constructing a closed orientable graph manifold whose fundamental group does not embed in $\mathrm{GL}_4(K)$ over any field $K$. Thus any uniform upper bound on $\operatorname{ldim}_{\mathbb R}\pi_1(M)$ for compact $3$-manifolds $M$ must be at least~$5$. Aschenbrenner, Friedl, and Wilton~\cite[Question~7.3.1(2)]{AFW} asked whether such a bound exists, singling out the Seifert case (see also~\cite[Problem~3.37(b), Remark~(2)]{BKR}).

Przytycki and Wise~\cite[Corollary~1.2]{PW} proved linearity for mixed $3$-manifold groups. Wise~\cite[Corollaries~5 and~6]{Wise} and, independently, Wu and Ye~\cite[Theorem~0.1 and Corollary~0.2]{WY} established linearity for closed graph manifolds, completing the proof of linearity for all compact $3$-manifold groups. These proofs give no uniform upper bound on the dimension of a faithful representation.

The preprint~\cite[Theorem~A]{Uniform}, contributed to Hexagon by Wenbiao Liu, states a uniform bound of $1372$ for compact orientable irreducible graph manifolds with empty or toroidal boundary.\footnote{The Hexagon record for version~1 of~\cite{Uniform} describes the text as primarily AI-generated and states that no part of the contribution has been checked and understood by any human. Neither the manuscript nor its Hexagon record contains an explicit statement by Liu that he takes full responsibility for the mathematical content.} For Seifert fibered spaces in this class, the estimates in~\cite[Section~5.3]{Uniform} yield a bound of $48$ when the base is orientable and hence $96$ after allowing for the orientation double cover of the base. For a hyperbolic base orbifold with underlying surface $S^2$, the bound given there is $13$. We mention these bounds for comparison. Our proofs do not rely on any result from~\cite{Uniform}.

For Seifert fibered spaces we obtain the following uniform bound.

\begin{theorem}\label{thm:uniform}
For every compact connected Seifert fibered space $M$,
\[
  \operatorname{ldim}_{\mathbb R}\pi_1(M)\le 10.
\]
If $M$ is nonorientable, then $\operatorname{ldim}_{\mathbb R}\pi_1(M)\le5$.
\end{theorem}

\medskip
Theorem~\ref{thm:uniform} follows from Theorem~\ref{thm:main} and Corollary~\ref{cor:nonorientable}, which give more precise bounds in terms of the base orbifold and the orientability of $M$.

\begin{theorem}\label{thm:main}
Let $M$ be a compact connected orientable Seifert fibered space with orientable base orbifold $X$. Then $\operatorname{ldim}_{\mathbb R}\pi_1(M)\le n$, where $n$ may be chosen as follows.
\begin{enumerate}
\item $n=2$ if $\partial X\ne\varnothing$ and $X$ is nonhyperbolic.
\item $n=3$ if $\partial X\ne\varnothing$ and $X$ is hyperbolic.
\item $n=4$ if $X$ is closed and nonhyperbolic.
\item $n=5$ if $X$ is closed, hyperbolic, and not a triangle orbifold.
\newpage
\displayspacing{5}
\item If $X=S^2(p,q,r)$ is hyperbolic with $2\le p\le q\le r$, then
\[
 n=\begin{cases}
 7 & \text{if } p\ge3,\\
 9 & \text{if } p=2\text{ and }q\ge4,\\
 7 & \text{if } (p,q)=(2,3)\text{ and }r\text{ is even},\\
 10 & \text{if } (p,q)=(2,3)\text{ and }r\text{ is odd}.
 \end{cases}
\]
\end{enumerate}
\end{theorem}

The orientation double cover and Scott's classification give the remaining bounds.

\begin{corollary}\label{cor:nonorientable}
Let $M$ be a compact connected Seifert fibered space with base orbifold $X$.
\begin{enumerate}
\item If $M$ is orientable and $X$ is nonorientable, then $\operatorname{ldim}_{\mathbb R}\pi_1(M)\le n$, where
\begin{enumerate}
\item[(i)] $n=4$ if $X$ is closed and nonhyperbolic,
\item[(ii)] $n=6$ if $\partial X\ne\varnothing$,
\item[(iii)] $n=10$ if $X$ is closed and hyperbolic.
\end{enumerate}
\item If $M$ is nonorientable, then $\operatorname{ldim}_{\mathbb R}\pi_1(M)\le5$.
\end{enumerate}
\end{corollary}

Theorem~\ref{thm:main} and Corollary~\ref{cor:nonorientable} leave open whether dimension~$10$ is ever necessary.

\medskip
\noindent\textbf{Conjecture.} \emph{The uniform upper bound $10$ in Theorem~\ref{thm:uniform} is sharp.}

\medskip
\noindent\textit{Remark.} To prove the conjecture, it suffices to find a single compact connected Seifert fibered space $M$ such that $\pi_1(M)$ does not embed in $\mathrm{GL}_9(\mathbb R)$. By Corollary~\ref{cor:nonorientable}, such an $M$ must be orientable. If its base orbifold is also orientable, Theorem~\ref{thm:main} leaves only the case $S^2(2,3,r)$ with $r\ge7$ odd. The smallest such value is $r=7$. We suspect that the Brieskorn homology sphere $\Sigma(2,3,7)$, which is Seifert fibered over $S^2(2,3,7)$~\cite{Milnor}, provides such an example.

\medskip
\noindent\textbf{Organization.}
Section~\ref{subsec:orbifolds} reviews the fundamental groups and Euler characteristics of two-dimensional orbifolds.
Section~\ref{subsec:representations} discusses the holonomy module, symmetric powers, and induced representations.
Section~\ref{subsec:cohomology} sets out our conventions for group cohomology and recalls Weil's formula and the cup product pairing given by Poincar\'e duality.
Suppose $M$ and its base $X$ are orientable, with $X$ closed and hyperbolic. In Section~\ref{sec:base} we construct a faithful real module $V$ for $\Gamma=\pi_1^{\mathrm{orb}}(X)$ with $\dim V\le8$ and $H^1(\Gamma,V)\ne0$. The holonomy module suffices except for triangle groups. By Poincar\'e duality, the real extension class of the fibration is a cup product. In Section~\ref{sec:central} we use this to represent $\pi_1(M)$ faithfully in dimension $\dim V+2\le10$ (see~\cite[Lemma~3.1]{Uniform} for a relative version).
In Section~\ref{sec:proofs} we prove Theorem~\ref{thm:main} and Corollary~\ref{cor:nonorientable}, from which we deduce Theorem~\ref{thm:uniform} in Section~\ref{sec:uniform}.

\displayspacing{3.5}
\section{Preliminaries}\label{sec:prelim}

\subsection{Two-dimensional orbifolds}\label{subsec:orbifolds}\leavevmode\par\nobreak\noindent
Let $F$ be a compact connected orientable surface of genus $g$ with $\ell$ boundary components. Write $X=F(q_1,\ldots,q_s)$ for the orbifold with $|X|=F$ and cone points of orders $q_i\ge2$. Let $\Gamma=\pi_1^{\mathrm{orb}}(X)$, with cone generators $Q_i$ and boundary loops $t_j$. Following Scott~\cite[pp.~423--424, 427]{Scott}, we obtain
\begin{gather}
 \Gamma=\left\langle
 \begin{gathered}
  a_1,b_1,\ldots,a_g,b_g,\\
  Q_1,\ldots,Q_s,t_1,\ldots,t_\ell
 \end{gathered}
 \ \middle|\
 \begin{gathered}
  Q_i^{q_i}=1\quad (1\leq i\leq s),\\
  \textstyle\bigl(\prod_{k=1}^g[a_k,b_k]\bigr)\,Q_1\cdots Q_s\,t_1\cdots t_\ell=1
 \end{gathered}
 \right\rangle,\label{eq:pres}\\[3pt]
 \chi_{\mathrm{orb}}(X)=\chi(F)-\sum_{i=1}^s\left(1-\frac1{q_i}\right)
 =2-2g-\ell-\sum_{i=1}^s\left(1-\frac1{q_i}\right).\label{eq:euler}
\end{gather}
We call $X$ \emph{hyperbolic} if $\chi_{\mathrm{orb}}(X)<0$ and \emph{nonhyperbolic} otherwise. It is a well-known result that a closed orientable $2$-orbifold $X$ admits a hyperbolic metric with cone angles $2\pi/q_i$ if and only if $\chi_{\mathrm{orb}}(X)<0$~\cite[Theorems~2.3--2.5 and p.~428]{Scott}.

For a triangle orbifold $X=S^2(p,q,r)$, write $(x,y,z)=(Q_1,Q_2,Q_3)$. Then
\begin{equation}\label{eq:triangle}
\Gamma=\Delta(p,q,r)=\langle x,y,z\mid x^p=y^q=z^r=xyz=1\rangle,
\qquad \chi_{\mathrm{orb}}(X)=\frac1p+\frac1q+\frac1r-1.
\end{equation}

If $\partial X\ne\varnothing$, we form the \emph{double} $DX$ by gluing two copies of $X$ along $\partial X$ by the identity. Then $DX$ is closed and orientable, with $\chi_{\mathrm{orb}}(DX)=2\chi_{\mathrm{orb}}(X)$ by~\eqref{eq:euler}. If $X$ is hyperbolic, each inclusion $X\hookrightarrow DX$ induces an injection on orbifold fundamental groups~\cite[p.~108]{Henack}.

For nonorientable $X$ with only cone singularities, the \emph{orientation double cover} $\widehat X\to X$ has two lifts of each cone point, both of the same order, and $\chi_{\mathrm{orb}}(\widehat X)=2\chi_{\mathrm{orb}}(X)$~\cite[pp.~426--427]{Scott}.

\newpage
\linespread{.98}\selectfont
\displayspacing{2.3}
\enlargethispage{.5\baselineskip}
\subsection{Representations of orbifold groups}\label{subsec:representations}\leavevmode\par\nobreak\noindent
All representations are finite-dimensional, and dimensions are over $\mathbb R$ unless otherwise indicated. For $D\colon G\to\mathrm{GL}(V)$, write $\gamma\cdot v=D(\gamma)v$, $V^\gamma=\ker(D(\gamma)-I_V)$, and $V^G=\bigcap_{\gamma\in G}V^\gamma$. The dual action on $V^*$ is $\gamma\cdot\lambda=\lambda\circ D(\gamma)^{-1}$.

Let $W$ be a complex $G$-module and let $T\colon W\to W$ be a $\mathbb C$-antilinear involution commuting with the $G$-action. Its fixed space $V=\{w\in W:T(w)=w\}$ is a $G$-invariant real subspace. For every $w\in W$ we have
\[
 w=u+iv,\qquad u=\frac{w+T(w)}{2},\qquad v=\frac{w-T(w)}{2i}.
\]
Since $T$ is $\mathbb C$-antilinear and $T^2=I$, both $u$ and $v$ lie in $V$. Also, $T$ acts as $-I$ on $iV$, so $V\cap iV=0$. Thus $W=V\oplus iV$ as real $G$-modules and $\dim_{\mathbb R}V=\dim_{\mathbb C}W$. For every $\gamma\in G$, we have
\begin{equation}\label{eq:fixed-spaces}
 W^\gamma=V^\gamma\oplus iV^\gamma,\qquad
 \dim_{\mathbb C}W^\gamma=\dim_{\mathbb R}V^\gamma.
\end{equation}

\smallskip
\noindent\emph{The holonomy module.}
On $\mathbb R^3=\mathbb R^2\times\mathbb R$ use the Lorentz form $\langle(w,t),(w',t')\rangle_{2,1}=w\cdot w'-tt'$ and realize the hyperbolic plane as
\[
 \mathbb H^2=\{(w,t)\in\mathbb R^2\times\mathbb R:\|w\|^2-t^2=-1,\ t>0\}.
\]
The sheet-preserving Lorentz group $\mathrm O^+(2,1)$ and its determinant-one subgroup satisfy
\[
 \mathrm{Isom}(\mathbb H^2)\cong\mathrm O^+(2,1),\qquad
 \mathrm{Isom}^+(\mathbb H^2)\cong\mathrm{SO}^+(2,1)\cong\mathrm{PSL}_2(\mathbb R).
\]
For closed orientable hyperbolic $X$, the deck action gives the faithful holonomy representation
\[
 j\colon\Gamma\hookrightarrow\mathrm{Isom}^+(\mathbb H^2)\cong\mathrm{SO}^+(2,1)\subseteq\mathrm{SL}_3(\mathbb R).
\]
We call $U=\mathbb R^3$ with this $\Gamma$-action the \emph{holonomy module}.
We also view $j$ as a representation into $\mathrm{PSL}_2(\mathbb R)$. A \emph{lift} of $j(\gamma)$ is a matrix $A\in\mathrm{SL}_2(\mathbb R)$ whose image under the quotient map $\mathrm{SL}_2(\mathbb R)\to\mathrm{PSL}_2(\mathbb R)$ is $j(\gamma)$. The two lifts are $A$ and $-A$.

For a standard cone generator $Q$ of order $q$, the isometry $j(Q)$ is a rotation through $\theta=\pm2\pi/q$. The two lifts of $j(Q)$ to $\mathrm{SL}_2(\mathbb R)$ are conjugate to $R_\theta$ and $-R_\theta$, respectively, where
\[
 R_\theta=\begin{pmatrix}
 \cos(\theta/2)&\sin(\theta/2)\\
 -\sin(\theta/2)&\cos(\theta/2)
 \end{pmatrix}.
\]
The eigenvalues of $R_\theta$ are $e^{\pm\pi i/q}$, so the two lifts of $j(Q)$ have traces $\pm2\cos(\pi/q)$.

\smallskip
\noindent\emph{Symmetric powers.}
Let $F=\mathbb R$ or $\mathbb C$, and let $e_1,e_2$ be the standard basis of $F^2$. For $n\ge1$, identify $\operatorname{Sym}^n(F^2)$ with the homogeneous polynomials of degree $n$ in $e_1,e_2$. Then $\mathrm{GL}_2(F)$ acts by
\[
 A=\begin{pmatrix}a&b\\c&d\end{pmatrix},\qquad
 (\operatorname{Sym}^n A)P(e_1,e_2)=P(ae_1+ce_2,be_1+de_2).
\]
For a $\mathbb C$-antilinear map $J$ on $\mathbb C^2$, define
\[
 (\operatorname{Sym}^n J)\left(\sum_{k=0}^n a_k e_1^{n-k}e_2^k\right)
 =\sum_{k=0}^n \overline{a_k}(Je_1)^{n-k}(Je_2)^k.
\]
The coefficients are conjugated because $J(\lambda v)=\bar\lambda J(v)$. This defines a $\mathbb C$-antilinear map satisfying
\[
 (\operatorname{Sym}^n J)(v_1\cdots v_n)=(Jv_1)\cdots(Jv_n).
\]
Applying this identity twice gives
\[
 (\operatorname{Sym}^n J)^2=\operatorname{Sym}^n(J^2).
\]

If $A$ has eigenvalues $\lambda,\lambda^{-1}$, then the $n+1$ eigenvalues of $\operatorname{Sym}^n A$, with multiplicities, are
\[
 \lambda^n,\quad \lambda^{n-2},\quad \ldots,\quad \lambda^{2-n},\quad \lambda^{-n}.
\]
Hence $\det(\operatorname{Sym}^n A)=1$.

For $m\ge1$, the identity $\operatorname{Sym}^{2m}(-A)=\operatorname{Sym}^{2m}A$ makes the action independent of the choice of lift, so $\operatorname{Sym}^{2m}$ descends to $\mathrm{PSL}_2(\mathbb R)$. The resulting representation is faithful. Indeed, if $A\in\mathrm{SL}_2(\mathbb R)$ acts trivially, comparing the coefficients of $e_1^{2m}$ and $e_2^{2m}$ in $(Ae_i)^{2m}=e_i^{2m}$ gives $Ae_i=\pm e_i$ for $i=1,2$. Since $\det A=1$, the signs agree and $A=\pm I_2$. Composing with $j$ therefore gives a faithful $\Gamma$-action on $\operatorname{Sym}^{2m}(\mathbb R^2)$.

Since $\Gamma$ acts by real matrices in the standard monomial basis, complex conjugation commutes with the $\Gamma$-action. By~\eqref{eq:fixed-spaces}, we may therefore compute the dimension of the fixed space of $Q$ over $\mathbb C$. For either lift of $j(Q)$, choose an eigenbasis $u,v$ with eigenvalues $\pm e^{\pi i/q}$ and $\pm e^{-\pi i/q}$, respectively, with the same choice of sign. Since $(\pm1)^{2m}=1$, the monomials $u^{m+k}v^{m-k}$, $-m\le k\le m$, form an eigenbasis for the action of $Q$ on $\operatorname{Sym}^{2m}(\mathbb C^2)$, with corresponding eigenvalues $e^{2\pi ik/q}$. Thus $u^{m+k}v^{m-k}$ is fixed exactly when $q\mid k$. Counting the multiples of $q$ in $[-m,m]$ gives (cf.~\cite[Section~5.3]{Uniform})
\[
 \dim_{\mathbb R}\bigl(\operatorname{Sym}^{2m}(\mathbb R^2)\bigr)^Q
 =1+2\left\lfloor\frac{m}{q}\right\rfloor.
\]

\newpage
\linespread{1.01}\selectfont
\displayspacing{3.5}
\enlargethispage{.5\baselineskip}
\noindent\emph{Induced representations.}
In Section~\ref{sec:proofs} we use induction to pass from a double cover to the original manifold.

\begin{lemma}[{\cite[(D.2)]{AFW}}]\label{lem:induced}
If a subgroup of index $k<\infty$ in $G$ has a faithful real representation of dimension $d\ge1$, then $G$ has one of dimension $kd$.
\end{lemma}

\subsection{Group cohomology, Weil's formula, and Poincar\'{e} duality}\label{subsec:cohomology}\leavevmode\par\nobreak\noindent
For a left $G$-module $A$, put $C^0(G,A)=A$ and $C^i(G,A)=\operatorname{Map}(G^i,A)$ for $i\ge1$, with pointwise addition. We take $\mathbb Z$ and $\mathbb R$ to be trivial $G$-modules. Our sign convention is given by the following coboundary maps.
\[
\renewcommand{\arraystretch}{1.21}
\setlength{\arraycolsep}{5pt}
\begin{array}{cccr@{\;=\;}l}
\toprule
i & C^i(G,A) & \text{Cochain} & \multicolumn{2}{c}{\text{Coboundary }\delta\colon C^i(G,A)\to C^{i+1}(G,A)}\\
\midrule
0 & A & v & (\delta v)(\gamma) & \gamma\cdot v-v\\
1 & \operatorname{Map}(G,A) & f & (\delta f)(\gamma_1,\gamma_2) & \gamma_1\cdot f(\gamma_2)-f(\gamma_1\gamma_2)+f(\gamma_1)\\
2 & \operatorname{Map}(G^2,A) & c & (\delta c)(\gamma_1,\gamma_2,\gamma_3) & \gamma_1\cdot c(\gamma_2,\gamma_3)-c(\gamma_1\gamma_2,\gamma_3)+c(\gamma_1,\gamma_2\gamma_3)-c(\gamma_1,\gamma_2)\\
\bottomrule
\end{array}
\]
For $i=1,2$, the cocycle and coboundary groups are
\[
 Z^i(G,A)=\ker\bigl(\delta\colon C^i(G,A)\to C^{i+1}(G,A)\bigr),\qquad
 B^i(G,A)=\operatorname{im}\bigl(\delta\colon C^{i-1}(G,A)\to C^i(G,A)\bigr).
\]
We write $H^i(G,A)=Z^i(G,A)/B^i(G,A)$ and denote the cohomology class of a cocycle $u$ by $[u]$. In particular, $u\in Z^1(G,A)$ if and only if $u(\gamma_1\gamma_2)=u(\gamma_1)+\gamma_1\cdot u(\gamma_2)$ for all $\gamma_1,\gamma_2\in G$.

A $G$-module homomorphism $\psi\colon A\to B$ induces a map $\psi_*\colon H^i(G,A)\to H^i(G,B)$. In Section~\ref{sec:central} we use the map in degree two induced by $\mathbb Z\hookrightarrow\mathbb R$.

\smallskip
\noindent\emph{Weil's formula.} Let $X$ be closed, orientable, and hyperbolic, of genus $g$ with $s$ cone points. For a real representation $D\colon\Gamma\to\mathrm{GL}(V)$ of dimension $d$, we have~\cite[no.~6, p.~156]{Weil}
\[
\dim_{\mathbb R} H^1(\Gamma,V)
= (2g-2)d+\dim_{\mathbb R} V^\Gamma+\dim_{\mathbb R}(V^*)^\Gamma
 +\sum_{i=1}^s\operatorname{rank}_{\mathbb R}(\mathrm{id}_V-D(Q_i)).
\]
Since $\operatorname{rank}_{\mathbb R}(\mathrm{id}_V-D(Q_i))=d-\dim_{\mathbb R}V^{Q_i}$, we obtain
\begin{equation}\label{eq:weil}
\dim_{\mathbb{R}} H^{1}(\Gamma, V)
= (2g + s - 2)d + \dim_{\mathbb{R}} V^{\Gamma} + \dim_{\mathbb{R}} (V^{*})^{\Gamma}
  - \sum_{i=1}^{s} \dim_{\mathbb{R}} V^{Q_{i}}.
\end{equation}

\smallskip
\noindent\emph{Cup products and duality.} For a real representation $D\colon G\to\mathrm{GL}(V)$, the evaluation pairing $V^*\otimes V\to\mathbb R$ defines the cup product on $1$-cochains by
\begin{equation}\label{eq:cup}
\begin{gathered}
\cup\colon C^1(G,V^*)\times C^1(G,V)\longrightarrow C^2(G,\mathbb R),\\[2pt]
(\alpha \cup \beta)(\gamma_1,\gamma_2) = \alpha(\gamma_1)(\gamma_1 \cdot \beta(\gamma_2)) = \alpha(\gamma_1)(D(\gamma_1)\beta(\gamma_2)).
\end{gathered}
\end{equation}
Passing to cohomology gives the bilinear map
\[
 H^1(G,V^*)\times H^1(G,V)\longrightarrow H^2(G,\mathbb R),
 \qquad ([\alpha],[\beta])\longmapsto [\alpha\cup\beta].
\]

For $X$ as above, we have $H_2(\Gamma,\mathbb R)\cong\mathbb R$~\cite[Section~1]{Huebschmann}, so $H^2(\Gamma,\mathbb R)\cong\mathbb R$ by the universal coefficient theorem. Since $X$ has contractible universal cover and a finite surface cover~\cite[Theorem~2.5]{Scott}, its cohomology with local coefficients agrees with group cohomology~\cite[Lemma~2.13]{Porti}. For every real $\Gamma$-module $V$, Poincar\'e duality~\cite[Theorem~2.14]{Porti} gives a perfect pairing
\begin{equation}\label{eq:pd}
H^{1}(\Gamma, V^{*}) \times H^{1}(\Gamma, V) \longrightarrow H^{2}(\Gamma, \mathbb{R}) \cong \mathbb{R}.
\end{equation}

\section{Representations of hyperbolic base groups}\label{sec:base}

In this section we construct faithful real representations of $\Gamma=\pi_1^{\mathrm{orb}}(X)$, where $X$ is a compact connected orientable hyperbolic $2$-orbifold. To apply the cup product construction of Lemma~\ref{lem:extension}(1) when $X$ is closed, we seek a faithful real $\Gamma$-module $V$ with $\dim V\le8$ and $H^1(\Gamma,V)\ne0$. The holonomy module has these properties except for triangle orbifolds, which we treat first. For a base with boundary, we need only an embedding of $\Gamma$ in $\mathrm{SL}_3(\mathbb R)$. We obtain it from the double of $X$ in Proposition~\ref{prop:base}(2).

\displayspacing{5}
\subsection{Representations of triangle groups}\leavevmode\par\nobreak\noindent
We begin with the family $\Delta(2,3,r)$ for odd $r$, which gives the largest bound in Theorem~\ref{thm:main}.

\begin{lemma}\label{lem:triangle}
For odd $r\ge7$, the group $\Delta=\Delta(2,3,r)$ has a faithful real module $V$ with $\dim V=8$ and $\dim H^1(\Delta,V)=2$.
\end{lemma}
\newpage
\begin{proof}
\linespread{.98}\selectfont
\displayspacing{2.3}
\enlargethispage{.5\baselineskip}
We will construct $V$ as an invariant real subspace of $W=\mathbb C^2\otimes_{\mathbb C}\operatorname{Sym}^3(\mathbb C^2)$. The first factor ensures faithfulness, and we choose the second so that $W^z=0$.

\smallskip
\noindent\emph{Step 1. Construction of the representation.}\par\nobreak\noindent
Set $\zeta=e^{\pi i/r}$ and $t_\nu=\zeta^\nu+\zeta^{-\nu}=2\cos(\nu\pi/r)$. For each odd $\nu$ with $|t_\nu|<\sqrt3$, put
\begin{equation}\label{eq:triple}
 X_0=\begin{pmatrix} i&0\\0&-i\end{pmatrix},\qquad
 Y_\nu=\frac12\begin{pmatrix}1-it_\nu&\sqrt{3-t_\nu^2}\\-\sqrt{3-t_\nu^2}&1+it_\nu\end{pmatrix}.
\end{equation}
Both matrices lie in $\mathrm{SU}(2)$, and direct multiplication gives
\[
 X_0Y_\nu=\frac12
 \begin{pmatrix}
 t_\nu+i&i\sqrt{3-t_\nu^2}\\
 i\sqrt{3-t_\nu^2}&t_\nu-i
 \end{pmatrix}.
\]
We have $\operatorname{tr}Y_\nu=1$ and $\operatorname{tr}(X_0Y_\nu)=t_\nu=\zeta^\nu+\zeta^{-\nu}$. Since both matrices have determinant one, $Y_\nu$ has eigenvalues $e^{\pm\pi i/3}$, and $X_0Y_\nu$ has eigenvalues $\zeta^{\pm \nu}$. As $\nu$ is odd, we obtain
\[
 X_0^2=Y_\nu^3=(X_0Y_\nu)^r=-I_2.
\]

Let $k$ be the unique odd integer satisfying $2k=r\pm1$. Then $\gcd(k,2r)=1$ and
\[
 |t_k|=2\sin\frac{\pi}{2r}<|t_{3k}|=2\sin\frac{3\pi}{2r}<\sqrt3
 \qquad (r\ge7).
\]
Thus~\eqref{eq:triple} applies to both $\nu=k$ and $\nu=3k$. Let $\rho_3\colon\mathrm{SU}(2)\to\mathrm{GL}_{\mathbb C}(\operatorname{Sym}^3(\mathbb C^2))$ be the symmetric cube representation, given by $\rho_3(U)(v_1v_2v_3)=(Uv_1)(Uv_2)(Uv_3)$. Define $A,B,C\in\mathrm{GL}_{\mathbb C}(W)$ by
\[
\begin{aligned}
 A&=X_0\otimes\rho_3(X_0),\\
 B&=Y_k\otimes\rho_3(Y_{3k}),\\
 C&=(AB)^{-1}=(X_0Y_k)^{-1}\otimes\rho_3\bigl((X_0Y_{3k})^{-1}\bigr).
\end{aligned}
\]
Now $AB=(X_0Y_k)\otimes\rho_3(X_0Y_{3k})$ and $\rho_3(-I_2)=(-1)^3\,\mathrm{id}_{\operatorname{Sym}^3(\mathbb C^2)}$. Hence
\[
 A^2=B^3=(AB)^r=(-I_2)\otimes\bigl(-\mathrm{id}_{\operatorname{Sym}^3(\mathbb C^2)}\bigr)=\mathrm{id}_W,
 \qquad C^r=ABC=\mathrm{id}_W.
\]
By~\eqref{eq:triangle}, the assignment $x\mapsto A$, $y\mapsto B$, $z\mapsto C$ defines a representation $\rho\colon\Delta\to\mathrm{GL}_{\mathbb C}(W)$.

\smallskip
\noindent\emph{Step 2. Faithfulness.}\par\nobreak\noindent
Let $F(x,y)$ be the free group on two generators, and let $\pi\colon F(x,y)\to\Delta$ be the homomorphism sending them to $x$ and $y$, respectively. Since $z=(xy)^{-1}$, the elements $x$ and $y$ generate $\Delta$, so $\pi$ is surjective. Given $\gamma\in\ker\rho$, choose a word $w=w(x,y)\in F(x,y)$ with $\pi(w)=\gamma$. Substituting $A^{\pm1},B^{\pm1}$ for $x^{\pm1},y^{\pm1}$ gives \mbox{$w(A,B)=\rho(\pi(w))=\rho(\gamma)=\mathrm{id}_W$}. Set
\[
 M=w(X_0,Y_k),\qquad N=\rho_3\bigl(w(X_0,Y_{3k})\bigr).
\]
Since tensor products respect multiplication and inversion, $w(A,B)=M\otimes N$. Put $\mathcal S=\operatorname{Sym}^3(\mathbb C^2)$. Using the standard basis $e_1,e_2$ of $\mathbb C^2$, identify $W$ with $\mathcal S\oplus\mathcal S$ via
\[
 e_1\otimes u+e_2\otimes v\longmapsto (u,v).
\]
Write $M=(m_{ij})$. For $u,v\in\mathcal S$, we have
\[
 (M\otimes N)(u,v)=(m_{11}Nu+m_{12}Nv,\,m_{21}Nu+m_{22}Nv).
\]
Since $M\otimes N=\mathrm{id}_W$, setting $v=0$ and $u=0$ in turn gives
\[
 m_{11}N=m_{22}N=\mathrm{id}_{\mathcal S},\qquad m_{12}N=m_{21}N=0.
\]
As $N$ is invertible, $m_{12}=m_{21}=0$ and $m_{11}=m_{22}$. Thus $M=m_{11}I_2$.

Let $A_1,B_1\in\mathrm{SL}_2(\mathbb R)$ be arbitrary lifts of $j(x),j(y)$, respectively. By Section~\ref{subsec:representations}, $\operatorname{tr} A_1=2\cos(\pi/2)=0$ and $\operatorname{tr} B_1=\pm 2\cos(\pi/3)=\pm1$. Choose the sign of $B_1$ so that $\operatorname{tr}B_1=1$. Since $xyz=1$, the matrix $(A_1B_1)^{-1}$ is a lift of $j(z)$. By Section~\ref{subsec:representations},
\[
 \operatorname{tr}(A_1B_1)
 =\operatorname{tr}\bigl((A_1B_1)^{-1}\bigr)
 =\pm 2\cos(\pi/r)=\pm t_1.
\]
We can now choose the sign of $A_1$ so that $\operatorname{tr}(A_1B_1)=t_1$ while keeping $\operatorname{tr}A_1=0$. Since $w(A_1,B_1)$ is a lift of $j(\gamma)$ and $j$ is faithful, it suffices to show that $w(A_1,B_1)=\pm I_2$.

To compare $(X_0,Y_k)$ with $(A_1,B_1)$, we first establish a formula valid for any pair $R,S\in\mathrm{SL}_2(\mathbb C)$ with $\operatorname{tr}R=0$ and $\operatorname{tr}S=1$. Put $t=\operatorname{tr}(RS)$. Cayley--Hamilton gives $R^{-1}=-R$, $S^{-1}=I_2-S$ and $RS+S^{-1}R^{-1}=tI_2$. Thus
\[
 R^2=-I_2,\qquad S^2=S-I_2,\qquad SR=tI_2+R-RS.
\]
Eliminating inverses, moving all $R$'s to the left of all $S$'s and reducing squares, we obtain
\[
 w(R,S)=P_0(t)I_2+P_1(t)R+P_2(t)S+P_3(t)RS,
\]
where the polynomials $P_i\in\mathbb Z[t]$ depend only on $w$.

\newpage
\linespread{.98}\selectfont
\displayspacing{2.3}
\enlargethispage{.5\baselineskip}
\noindent Apply this formula to $(X_0,Y_k)$. Put $p_j=P_j(t_k)$ for $0\le j\le3$ and $s=\frac12\sqrt{3-t_k^2}>0$. By~\eqref{eq:triple},
\[
\begin{aligned}
 M&=p_0I_2+p_1X_0+(p_2I_2+p_3X_0)Y_k\\
  &=\begin{pmatrix}
 p_0+ip_1+\frac12(1-it_k)(p_2+ip_3)&s(p_2+ip_3)\\
 -s(p_2-ip_3)&p_0-ip_1+\frac12(1+it_k)(p_2-ip_3)
 \end{pmatrix}.
\end{aligned}
\]
Since $M=m_{11}I_2$ and $s>0$, we have $p_2+ip_3=p_2-ip_3=0$, so $p_2=p_3=0$. Equating the diagonal entries now gives $p_0+ip_1=p_0-ip_1$, so $p_1=0$.

Since $\gcd(k,2r)=1$, there is a Galois automorphism $\sigma_k$ of $\mathbb Q(\zeta)$ defined by $\sigma_k(\zeta)=\zeta^k$. As $\sigma_k(t_1)=t_k$ and $P_i\in\mathbb Z[t]$, we have
\[
 P_i(t_1)=\sigma_k^{-1}\bigl(P_i(t_k)\bigr)=0,\qquad i=1,2,3.
\]
Now take $R=A_1$ and $S=B_1$, so that $t=\operatorname{tr}(A_1B_1)=t_1$. The above formula gives
\[
 w(A_1,B_1)=P_0(t_1)I_2=\pm I_2,
\]
where the last equality follows from $\det w(A_1,B_1)=1$. Hence $j(\gamma)=1$, and the faithfulness of the holonomy gives $\gamma=1$.

\smallskip
\noindent\emph{Step 3. A real $\Delta$-module $V$ with $\dim V=8$.}\par\nobreak\noindent
Let $\mathrm{SU}(2)$ act on $\mathbb C^2$ by left multiplication. For $\xi=(u,v)^{\mathsf T}$, set $J\xi=(-\bar v,\bar u)^{\mathsf T}$. Then $J$ is $\mathbb C$-antilinear, $J^2=-\mathrm{id}_{\mathbb C^2}$, and $J(U\xi)=U(J\xi)$ for all $U\in\mathrm{SU}(2)$. Thus $J_3=\operatorname{Sym}^3 J$ commutes with $\rho_3(U)$ and satisfies $J_3^2=\operatorname{Sym}^3(J^2)=\rho_3(-I_2)=-\mathrm{id}_{\operatorname{Sym}^3(\mathbb C^2)}$. For $T=J\otimes J_3$, we have
\[
 T\rho(x)=(J\otimes J_3)(X_0\otimes\rho_3(X_0))
 =JX_0\otimes J_3\rho_3(X_0)
 =X_0J\otimes\rho_3(X_0)J_3=\rho(x)T.
\]
Similarly, $T\rho(y)=\rho(y)T$. Since $x,y$ generate $\Delta$, $T$ is $\Delta$-equivariant. It is a $\mathbb C$-antilinear involution since $T^2=J^2\otimes J_3^2=\mathrm{id}_W$.

By Section~\ref{subsec:representations}, $V=\{w\in W:T(w)=w\}$ is $\Delta$-invariant and $W=V\oplus iV$. Thus $\dim_{\mathbb R} V=\dim_{\mathbb C} W=8$. Any element fixing $V$ pointwise also fixes $iV$ pointwise, so Step~2 gives faithfulness.

\smallskip
\noindent\emph{Step 4. Computing $\dim H^1(\Delta,V)$.}\par\nobreak\noindent
By~\eqref{eq:fixed-spaces}, $\dim_{\mathbb R}V^\gamma=\dim_{\mathbb C}W^\gamma$ for every $\gamma\in\Delta$. Each $U\in\mathrm{SU}(2)$ is unitary and hence has an eigenbasis $u,v$ with eigenvalues $\lambda,\lambda^{-1}$. By Section~\ref{subsec:representations}, the monomials $u^3,u^2v,uv^2,v^3$ form an eigenbasis for $\rho_3(U)$ with eigenvalues $\lambda^3,\lambda,\lambda^{-1},\lambda^{-3}$. For each $\gamma\in\{x,y,z\}$, choose eigenbases $(u_a)_{a=1}^2$ and $(v_b)_{b=1}^4$ for the two factors of $\rho(\gamma)$, with eigenvalues $\lambda_a$ and $\mu_b$, respectively. The eight tensors $u_a\otimes v_b$ form an eigenbasis of $W$. The eigenvalue of $u_a\otimes v_b$ is the product $\lambda_a\mu_b$, so the tensors with $\mu_b=\lambda_a^{-1}$ form a basis of $W^\gamma$.

Write $\eta=e^{\pi i/3}$. The two summands in the last column count how often $\lambda_1^{-1}$ and $\lambda_2^{-1}$ occur among $\mu_1,\ldots,\mu_4$, respectively.
\[
\renewcommand{\arraystretch}{1.14}
\begin{array}{c@{\qquad}c@{\qquad}c@{\qquad}c}
\toprule
 \gamma & \lambda_1,\lambda_2 & \mu_1,\mu_2,\mu_3,\mu_4 & \dim_{\mathbb R}V^\gamma\\
\midrule
 x & i,-i & -i,-i,i,i & 2+2=4\\
 y & \eta,\eta^{-1} & \eta^{-1},\eta,-1,-1 & 1+1=2\\
 z & \zeta^k,\zeta^{-k} & \zeta^{3k},\zeta^{-3k},\zeta^{9k},\zeta^{-9k} & 0+0=0\\
\bottomrule
\end{array}
\]
For $x$, $i$ pairs with both copies of $-i$, and $-i$ with both copies of $i$. For $y$, each reciprocal occurs once. For $z$, the exponents of a reciprocal pair would sum to a multiple of $2r$. The possible sums are $\pm2k,\pm4k,\pm8k,\pm10k$. None is divisible by $2r$, since $\gcd(k,2r)=1$ and $2r\ge14$. Thus $V^z=(V^*)^z=0$, so $V^\Delta=(V^*)^\Delta=0$. Weil's formula~\eqref{eq:weil} now gives
\[
 \dim H^1(\Delta,V)=8-4-2-0=2.\qedhere
\]
\end{proof}

\begin{lemma}\label{lem:triangles}
Let $\Delta=\Delta(p,q,r)$ be hyperbolic, with $2\le p\le q\le r$. Then $\Delta$ admits a faithful real module $V$ with $\dim V=n-2$ and $H^1(\Delta,V)\ne0$, where $n$ is as in Theorem~\ref{thm:main}(5).
\end{lemma}
\begin{proof}
For any real $\Delta$-module $W$, Weil's formula~\eqref{eq:weil} gives
\begin{equation}\label{eq:weil-triangle}
 \dim H^1(\Delta,W)\ge \dim W-\dim W^x-\dim W^y-\dim W^z.
\end{equation}
If $W^z=0$, then $(W^*)^z=0$, so $W^\Delta=(W^*)^\Delta=0$ and equality holds in~\eqref{eq:weil-triangle}.

For $m\ge1$, let $S_m=\operatorname{Sym}^{2m}(\mathbb R^2)$ with $\Delta$ acting via the holonomy $j$. By Section~\ref{subsec:representations}, $S_m$ is a faithful $\Delta$-module of dimension $2m+1$. Each generator $\gamma\in\{x,y,z\}$ acts with determinant one and $\dim S_m^\gamma=1+2\lfloor m/|\gamma|\rfloor$. Hyperbolicity excludes $p=q=2$, leaving three cases.

\smallskip
\noindent\emph{Case~(i). $p\ge3$.}\par\nobreak\noindent
Take $V=S_2$. Then $(\dim V^x,\dim V^y,\dim V^z)=(1,1,1)$, so~\eqref{eq:weil-triangle} gives $\dim H^1(\Delta,V)\ge5-3=2$.

\smallskip
\noindent\emph{Case~(ii). $p=2$ and $q\ge4$.}\par\nobreak\noindent
Take $V=S_3$. Then $(\dim V^x,\dim V^y,\dim V^z)=(3,1,1)$, so~\eqref{eq:weil-triangle} gives $\dim H^1(\Delta,V)\ge7-5=2$.

\newpage
\enlargethispage{.5\baselineskip}
\linespread{.96}\selectfont
\displayspacing{2.0}
\noindent\emph{Case~(iii). $(p,q)=(2,3)$.}\par\nobreak\noindent
Hyperbolicity gives $r\ge7$. If $r$ is odd, Lemma~\ref{lem:triangle} provides the required eight-dimensional module.

Suppose $r$ is even, so $r\ge8$. On $S_2$ the fixed dimensions $(3,1,1)$ sum to $\dim S_2$, so~\eqref{eq:weil-triangle} gives only the lower bound zero. To reduce this sum, we twist $S_2$ by the character $\chi\colon\Delta\to\{\pm1\}$ defined by $\chi(x)=\chi(z)=-1$ and $\chi(y)=1$. These signs satisfy~\eqref{eq:triangle} since $r$ is even. Set $V=\chi\otimes S_2$. To see that $V$ is faithful, suppose that $V(\gamma)=\chi(\gamma)S_2(\gamma)=I_5$. Taking determinants gives
\[
 1=\chi(\gamma)^5\det S_2(\gamma)=\chi(\gamma).
\]
Thus $S_2(\gamma)=I_5$, and hence $\gamma=1$ by faithfulness of $S_2$.

The twist leaves $y$ unchanged, while $V^x$ and $V^z$ are the $(-1)$-eigenspaces of $x$ and $z$ on $S_2$. The involution $x$ has a $(-1)$-eigenspace of dimension $5-3=2$, while none of the eigenvalues $e^{2\pi i k/r}$ of $z$, $|k|\le2$, equals $-1$ since $2<r/2$. Thus $(\dim V^x,\dim V^y,\dim V^z)=(2,1,0)$. Equality in~\eqref{eq:weil-triangle} gives $\dim H^1(\Delta,V)=5-2-1=2$.
\end{proof}

\goodbreak

\linespread{.96}\selectfont
\displayspacing{2.0}
\subsection{The choice of the base representation}\leavevmode\par\nobreak\noindent
We now combine the triangle group constructions with the holonomy representation.

\begin{proposition}\label{prop:base}
Let $X$ be a compact connected orientable hyperbolic $2$-orbifold with orbifold fundamental group $\Gamma$.
\begin{enumerate}
\item If $X$ is closed, then $\Gamma$ admits a faithful real module $V$ with $H^1(\Gamma,V)\ne0$ and
\[
\dim_{\mathbb R} V =
\begin{cases}
3 & \text{if $X$ is not a triangle orbifold,}\\
n-2 & \text{if $X$ is a triangle orbifold, with $n$ as in Theorem~\ref{thm:main}(5).}
\end{cases}
\]
\item If $\partial X\ne\varnothing$, then $\Gamma$ embeds in $\mathrm{SL}_3(\mathbb R)$.
\end{enumerate}
\end{proposition}

\begin{proof}
(1) Suppose $X$ is closed. We first show that the holonomy module $U$ has no nonzero invariant vectors. For $v=(w,t)\in U^\Gamma$, the function $f_v(x)=\langle v,x\rangle_{2,1}$ on $\mathbb H^2$ is $\Gamma$-invariant. It descends to a continuous function on the compact orbifold $X$ and is therefore bounded. Let $o=(0,0,1)$. For $\xi=(u,0)\in T_o\mathbb H^2=\mathbb R^2\times\{0\}$ with $\|u\|=1$, the geodesic starting at $o$ with velocity $\xi$ is
\[
 c_\xi(r)=\cosh r\,o+\sinh r\,\xi=(u\sinh r,\cosh r).
\]
Boundedness gives
\[
 0=\lim_{r\to\infty}\frac{f_v(c_\xi(r))}{\cosh r}
 =\lim_{r\to\infty}\big((w\cdot u)\tanh r-t\big)=w\cdot u-t.
\]
Applying this identity to $u$ and $-u$ gives $t=0$. Thus $w\cdot u=0$ for every unit vector $u$, so $w=0$ and hence $U^\Gamma=0$.

The nondegenerate Lorentz form defines an isomorphism $\Phi\colon U\to U^*$ by $\Phi(u)=\langle u,\cdot\rangle_{2,1}$. For $\gamma\in\Gamma$ and $u,v\in U$, invariance of the form gives
\[
 \Phi(\gamma u)(v)=\langle\gamma u,v\rangle_{2,1}
 =\langle u,\gamma^{-1}v\rangle_{2,1}=(\gamma\Phi(u))(v).
\]
Thus $\Phi$ is $\Gamma$-equivariant and $(U^*)^\Gamma=\Phi(U^\Gamma)=0$.

Each cone point generator $Q_i$ fixes a lift $p_i\in\mathbb H^2$ of the corresponding cone point and acts on $T_{p_i}\mathbb H^2$ by a nontrivial rotation. Since $U=\mathbb R p_i\oplus T_{p_i}\mathbb H^2$, we have $U^{Q_i}=\mathbb R p_i$. If $g$ is the genus of $|X|$ and $s$ is the number of cone points, Weil's formula~\eqref{eq:weil} gives
\[
\dim_{\mathbb R}H^1(\Gamma,U)=3(2g+s-2)-s=2(3g+s-3).
\]
As hyperbolicity excludes $(g,s)=(1,0)$, this dimension vanishes only for $(g,s)=(0,3)$. In that case apply Lemma~\ref{lem:triangles}. In all other cases take $V=U$.

\medskip
\noindent(2) If $\partial X\ne\varnothing$, the double $DX$ is closed, orientable, and hyperbolic by Section~\ref{subsec:orbifolds}. Restricting its holonomy representation to $\Gamma$ gives
\[
\Gamma = \pi_{1}^{\mathrm{orb}}(X) \hookrightarrow \pi_{1}^{\mathrm{orb}}(DX) \hookrightarrow \mathrm{SO}^{+}(2,1) \subseteq \mathrm{SL}_{3}(\mathbb{R}). \qedhere
\]
\end{proof}

\section{Representations of central extensions}\label{sec:central}

Let $G$ be a group and consider a central extension
\[
1 \longrightarrow \langle h \rangle \longrightarrow E \xrightarrow{\;\pi\;} G \longrightarrow 1, \qquad \langle h \rangle \cong \mathbb{Z}.
\]
Choose a set-theoretic section $\sigma\colon G\to E$ with $\sigma(1)=1$. Each element of $E$ has a unique expression $h^n\sigma(\gamma)$ with $n\in\mathbb Z$ and $\gamma\in G$.

Define $\kappa(\gamma_1,\gamma_2)\in\mathbb Z$ by
\[
 \sigma(\gamma_1)\sigma(\gamma_2) = h^{\kappa(\gamma_1,\gamma_2)}\sigma(\gamma_1\gamma_2).
\]
Associativity and the centrality of $h$ give
\[
 \kappa(\gamma_1,\gamma_2)+\kappa(\gamma_1\gamma_2,\gamma_3)=\kappa(\gamma_2,\gamma_3)+\kappa(\gamma_1,\gamma_2\gamma_3).
\]
Thus $\delta\kappa=0$, and $\sigma(1)=1$ gives $\kappa(1,\gamma)=\kappa(\gamma,1)=0$.

\linespread{.98}\selectfont
\newpage
\enlargethispage{.5\baselineskip}
\linespread{.98}\selectfont
\displayspacing{3.1}
\noindent In these coordinates the product in $E$ is
\begin{equation}\label{eq:extmult}
(h^{n}\sigma(\gamma_1))(h^{m}\sigma(\gamma_2)) = h^{n + m + \kappa(\gamma_1,\gamma_2)}\sigma(\gamma_1\gamma_2).
\end{equation}

The \emph{integral extension class} $[\kappa]\in H^2(G,\mathbb Z)$ is independent of the choice of section~\cite[Section~6.6]{Weibel}. Its image $e=\iota_*[\kappa]\in H^2(G,\mathbb R)$ under the inclusion $\iota\colon\mathbb Z\hookrightarrow\mathbb R$ is the \emph{real extension class}.
We also write $\kappa$ for the real-valued cocycle $\iota\circ\kappa$.

The pullback to $E$ of a faithful representation of $G$ has kernel $\langle h\rangle$. The following lemma shows how to detect $h$ using either a cup product or, when $e=0$, a scalar character.

\begin{lemma}\label{lem:extension}
Let $D\colon G\to\mathrm{GL}(V)$ be a faithful real representation of dimension $d\ge1$.
\begin{enumerate}
\item If $e=a\cup b$ for some $a\in H^1(G,V^*)$ and $b\in H^1(G,V)$, then $E$ admits a faithful real representation of dimension $d+2$.
\item If $e=0$ and $D(G)\subseteq\mathrm{SL}(V)$, then $E$ admits a faithful real representation of dimension $d$.
\end{enumerate}
\end{lemma}

\begin{proof}
(1) \emph{The cup product construction.} Choose cocycles $\alpha\in Z^1(G,V^*)$ and $\beta\in Z^1(G,V)$ representing $a$ and $b$, respectively. For $\gamma_1,\gamma_2\in G$, the $1$-cocycle condition and the definitions of the actions on $V^*$ and $V$ give
\[
\begin{aligned}
\alpha(\gamma_1\gamma_2)
 &= \alpha(\gamma_1)+\gamma_1\cdot\alpha(\gamma_2)
 = \alpha(\gamma_1)+\alpha(\gamma_2)\circ D(\gamma_1)^{-1},\\
\beta(\gamma_1\gamma_2)
 &= \beta(\gamma_1)+\gamma_1\cdot\beta(\gamma_2)
 = \beta(\gamma_1)+D(\gamma_1)\beta(\gamma_2).
\end{aligned}
\]
The cocycles $\kappa$ and $\alpha\cup\beta$ both represent $e$. Choose a $1$-cochain $f\colon G\to\mathbb R$ with $\delta f=\kappa-\alpha\cup\beta$. By~\eqref{eq:cup},
\begin{equation}\label{eq:cochain}
f(\gamma_1) + f(\gamma_2) + \alpha(\gamma_1)(D(\gamma_1)\beta(\gamma_2)) = \kappa(\gamma_1,\gamma_2) + f(\gamma_1\gamma_2).
\end{equation}
Define $\widetilde{\rho} \colon E \to \mathrm{GL}(\mathbb{R} \oplus V \oplus \mathbb{R})$ by
\[
\widetilde{\rho}(h^{n}\sigma(\gamma)) =
\begin{pmatrix}
1 & \alpha(\gamma) \circ D(\gamma) & n + f(\gamma) \\
0 & D(\gamma) & \beta(\gamma) \\
0 & 0 & 1
\end{pmatrix}.
\]
In the product $\widetilde{\rho}(h^n\sigma(\gamma_1))\widetilde{\rho}(h^m\sigma(\gamma_2))$, the cocycle identities give $\alpha(\gamma_1\gamma_2)\circ D(\gamma_1\gamma_2)$ and $\beta(\gamma_1\gamma_2)$ in the $(1,2)$ and $(2,3)$ blocks, respectively. The upper-right entry is
\[
 n+m+f(\gamma_1)+f(\gamma_2)+\alpha(\gamma_1)(D(\gamma_1)\beta(\gamma_2))
 =n+m+\kappa(\gamma_1,\gamma_2)+f(\gamma_1\gamma_2)
\]
by~\eqref{eq:cochain}. Comparing with~\eqref{eq:extmult} proves that $\widetilde{\rho}$ is a homomorphism.

The middle block and faithfulness of $D$ give $\ker\widetilde{\rho}\subseteq\langle h\rangle$. Since $\alpha(1)=\beta(1)=0$ and $\kappa(1,1)=0$, equation~\eqref{eq:cochain} gives $f(1)=0$. Thus the upper-right entry of $\widetilde{\rho}(h^n)$ is $n$, proving faithfulness.

\goodbreak\medskip
\noindent(2) \emph{The case $e=0$.} The real-valued cocycle $\kappa$ is now a coboundary. Choose $f_0\colon G\to\mathbb R$ with $\delta f_0=\kappa$. Since $G$ acts trivially on $\mathbb R$, we have
\[
 \kappa(\gamma_1,\gamma_2)=f_0(\gamma_1)+f_0(\gamma_2)-f_0(\gamma_1\gamma_2).
\]
Each element of $E$ has a unique expression $h^n\sigma(\gamma)$, so we may define $\tau\colon E\to\mathbb R$ by
\[
 \tau(h^n\sigma(\gamma))=n+f_0(\gamma).
\]
For $\tilde{\gamma}_1=h^n\sigma(\gamma_1)$ and $\tilde{\gamma}_2=h^m\sigma(\gamma_2)$, the multiplication law~\eqref{eq:extmult} gives
\[
\begin{aligned}
 \tau(\tilde{\gamma}_1\tilde{\gamma}_2)&=n+m+\kappa(\gamma_1,\gamma_2)+f_0(\gamma_1\gamma_2)\\
         &=n+m+f_0(\gamma_1)+f_0(\gamma_2)=\tau(\tilde{\gamma}_1)+\tau(\tilde{\gamma}_2).
\end{aligned}
\]
Thus $\tau$ is a homomorphism. Evaluating $\delta f_0=\kappa$ at $(1,1)$ gives $f_0(1)=0$, so $\tau(h)=1$.

Define a representation $\widetilde{\rho}\colon E\to\mathrm{GL}(V)$ by
\[
 \widetilde{\rho}(h^n\sigma(\gamma))
 =\exp\bigl(n+f_0(\gamma)\bigr)D(\gamma).
\]
Since $d=\dim V$ and $D(\gamma)\in\mathrm{SL}(V)$, we have $\det(cD(\gamma))=c^d\det D(\gamma)=c^d$ for $c\in\mathbb R$. If $\widetilde{\rho}(h^n\sigma(\gamma))=\mathrm{id}_V$, taking determinants gives $\exp(d(n+f_0(\gamma)))=1$. Thus $n+f_0(\gamma)=0$ and $D(\gamma)=\mathrm{id}_V$. Faithfulness of $D$ gives $\gamma=1$, whence $n=-f_0(1)=0$.
\end{proof}

\section{Proofs of Theorem~\ref{thm:main} and Corollary~\ref{cor:nonorientable}}\label{sec:proofs}

\begin{proof}[Proof of Theorem~\ref{thm:main}]
Both $M$ and its base $X$ are orientable. Write $\Gamma=\pi_1^{\mathrm{orb}}(X)$. In the hyperbolic cases, with or without boundary, the Seifert fibration gives a central extension (see~\cite[Theorem~2.5.2(1)]{AFW} and~\cite[Lemma~3.2, p.~432]{Scott})
\begin{equation}\label{eq:seifert}
1\longrightarrow\langle h\rangle\longrightarrow\pi_1(M)
 \xrightarrow{\ \pi\ }\Gamma\longrightarrow1,\qquad \langle h\rangle\cong\mathbb Z,
\end{equation}
where $h$ represents an oriented regular fiber. Denote the real extension class by $e\in H^2(\Gamma,\mathbb R)$. We use Lemma~\ref{lem:extension}(2) when $e=0$ and Lemma~\ref{lem:extension}(1) when $e\ne0$.

\newpage
\linespread{1.01}\selectfont
\displayspacing{7}
\noindent\emph{Part~(1). $\partial X\ne\varnothing$ and $X$ is nonhyperbolic.}\par\nobreak\noindent
By~\eqref{eq:euler}, the condition $\chi_{\mathrm{orb}}(X)\ge0$ is equivalent to
\[
 2g+\ell+\sum_{i=1}^s\left(1-\frac1{q_i}\right)\le2.
\]
Since $\ell\ge1$, we have $g=0$ and $\ell\in\{1,2\}$. Each cone point contributes at least $1/2$, with equality only for a cone point of order two. There are three possibilities.
\begin{enumerate}\setlength{\itemsep}{4pt}
\item[(i)] \emph{A disk with at most one cone point.}
Then $M$ is a solid torus and $\pi_1(M)\cong\mathbb Z$ embeds in $\mathrm{GL}_1(\mathbb R)$.
\item[(ii)] \emph{An annulus without cone points.}
Then $M\cong T^2\times[0,1]$ and $\pi_1(M)\cong\mathbb Z^2$ embeds in $\mathrm{GL}_1(\mathbb R)$ via $(m,n)\mapsto2^m3^n$.
\item[(iii)] \emph{The disk $D^2(2,2)$.}
Here $M$ is the orientable twisted $I$-bundle over the Klein bottle~\cite[Theorem~2.3(b)]{Hatcher}. The double cover $T^2\times[0,1]\to M$~\cite[proof of Lemma~1.5.5]{AFW} gives an index-two subgroup isomorphic to $\mathbb Z^2$. By~(ii) and Lemma~\ref{lem:induced}, the bound is~$2$.
\end{enumerate}

\medskip
\noindent\emph{Part~(2). $\partial X\ne\varnothing$ and $X$ is hyperbolic.}\par\nobreak\noindent
Since $\ell\ge1$, we can eliminate $t_\ell$ from~\eqref{eq:pres} to obtain
\[
 \Gamma\cong F_{2g+\ell-1}*(\mathbb Z/q_1\mathbb Z)*\cdots*(\mathbb Z/q_s\mathbb Z),
\]
where $F_k$ is free of rank $k$ and $F_0=\{1\}$. Each factor has zero second cohomology with real coefficients, and the same holds for the free product~\cite[Proposition~6.1.10 and Corollaries~6.2.7 and~6.2.10]{Weibel}. Thus $e=0$. Applying Lemma~\ref{lem:extension}(2) to the embedding $\Gamma\hookrightarrow\mathrm{SL}_3(\mathbb R)$ of Proposition~\ref{prop:base}(2) gives $\pi_1(M)\hookrightarrow\mathrm{GL}_3(\mathbb R)$.

\medskip
\noindent\emph{Part~(3). $X$ is closed and nonhyperbolic.}\par\nobreak\noindent
By Scott's classification~\cite[Theorem~5.3(ii)]{Scott}, $M$ has geometry $S^3$, $\mathbb E^3$, $\mathrm{Nil}$, or $S^2\times\mathbb R$. In the first three cases the full isometry group embeds in $\mathrm{GL}_4(\mathbb R)$~\cite[(C.11)]{AFW}, so the same holds for $\pi_1(M)$.

In the remaining case, project the deck group $\pi_1(M)$ to the second factor of $\mathrm{Isom}(S^2\times\mathbb R)=\mathrm O(3)\times\mathrm{Isom}(\mathbb R)$~\cite[p.~457]{Scott}. An element of the kernel acts by $(x,t)\mapsto(Ax,t)$ with $A\in\mathrm{SO}(3)$ since $M$ is orientable. Every such $A$ fixes a point of $S^2$, so freeness of the deck action makes the projection injective. Thus $\pi_1(M)\hookrightarrow\mathrm{Isom}(\mathbb R)\hookrightarrow\mathrm{GL}_2(\mathbb R)$.

\medskip
\noindent\emph{Parts~(4) and~(5). $X$ is closed and hyperbolic.}\par\nobreak\noindent
If $e=0$, apply Lemma~\ref{lem:extension}(2) to the holonomy representation $\Gamma\hookrightarrow\mathrm{SO}^+(2,1)\subseteq\mathrm{SL}_3(\mathbb R)$ to obtain the bound~$3$.

Suppose $e\ne0$. Take $V$ as in Proposition~\ref{prop:base}(1) and choose $0\ne b\in H^1(\Gamma,V)$. Since the pairing~\eqref{eq:pd} is perfect, the map
\[
 H^1(\Gamma,V^*)\longrightarrow H^2(\Gamma,\mathbb R)\cong\mathbb R,
 \qquad a\longmapsto a\cup b
\]
is nonzero and hence surjective. Choose $a$ with $a\cup b=e$. Lemma~\ref{lem:extension}(1) gives a faithful representation of $\pi_1(M)$ of dimension $\dim V+2$. This is $3+2=5$ in part~(4) and $(n-2)+2=n$ in part~(5).
\end{proof}

\displayspacing{7}
\linespread{1.01}\selectfont
\begin{proof}[Proof of Corollary~\ref{cor:nonorientable}]
(1) \emph{Suppose $M$ is orientable and $X$ is nonorientable.}
If $X$ is closed and nonhyperbolic, the proof of Theorem~\ref{thm:main}(3) uses only the orientability of $M$ and gives the bound~$4$ in~(i).

For~(ii) and~(iii), note that all singularities of $X$ are cone points since $M$ is orientable. Pulling back the fibration along the orientation double cover $\widehat X\to X$ gives a Seifert fibration $\widehat M\to\widehat X$ and a connected double cover $\widehat M\to M$~\cite[p.~431]{Scott}. Both $\widehat M$ and $\widehat X$ are orientable.
\begin{enumerate}
\item[(ii)] If $\partial X\ne\varnothing$, then $\partial\widehat X\ne\varnothing$. Theorem~\ref{thm:main}(1)--(2) gives a bound of $3$ for $\pi_1(\widehat M)$, so Lemma~\ref{lem:induced} gives the bound $2\cdot3=6$ for $\pi_1(M)$.
\item[(iii)] If $X$ is closed and hyperbolic, so is $\widehat X$. Each cone point lifts to two cone points, so $\widehat X$ has an even number of cone points and cannot be a triangle orbifold. Theorem~\ref{thm:main}(4) and Lemma~\ref{lem:induced} give the bound $2\cdot5=10$.
\end{enumerate}

\newpage
\noindent(2) \emph{Suppose $M$ is nonorientable.}
If $\partial M\ne\varnothing$, the Seifert fibrations on the two copies of $M$ agree along the boundary and give a Seifert fibration on the double $DM$. The double is nonorientable since it contains $\operatorname{int}(M)$ as an open subset. The folding map $DM\to M$ is a retraction, so $\pi_1(M)$ embeds in $\pi_1(DM)$. We may therefore assume that $M$ is closed.

Of the six Seifert geometries in Scott's classification~\cite[Theorem~5.3(ii)]{Scott}, three are excluded by the existence of an orientation-reversing deck transformation. Every orientation-reversing isometry of $S^3$ has a fixed point~\cite[p.~452]{Scott}, and every isometry of $\mathrm{Nil}$ or $\widetilde{\mathrm{SL}_2(\mathbb R)}$ preserves orientation~\cite[pp.~462, 467]{Scott}.

The remaining geometries are $S^2\times\mathbb R$, $\mathbb E^3$, and $\mathbb H^2\times\mathbb R$. Every isometry of either product preserves the product decomposition~\cite[pp.~457, 459]{Scott}. Using the affine action on $\mathbb R$ or $\mathbb E^3$ and taking block sums for the products gives
\begin{align*}
\mathrm{Isom}(S^2\times\mathbb R)&=\mathrm O(3)\times\mathrm{Isom}(\mathbb R)
  \hookrightarrow\mathrm{GL}_3(\mathbb R)\times\mathrm{GL}_2(\mathbb R)\hookrightarrow\mathrm{GL}_5(\mathbb R),\\
\mathrm{Isom}(\mathbb E^3)&=\mathbb R^3\rtimes\mathrm O(3)
  \hookrightarrow\mathrm{GL}_4(\mathbb R)\hookrightarrow\mathrm{GL}_5(\mathbb R),\\
\mathrm{Isom}(\mathbb H^2\times\mathbb R)&=\mathrm O^+(2,1)\times\mathrm{Isom}(\mathbb R)
  \hookrightarrow\mathrm{GL}_3(\mathbb R)\times\mathrm{GL}_2(\mathbb R)\hookrightarrow\mathrm{GL}_5(\mathbb R).
\end{align*}
Restricting these embeddings to the deck group gives the required bound.
\end{proof}

\section{Proof of Theorem~\ref{thm:uniform}}\label{sec:uniform}

Let $M$ be a compact connected Seifert fibered space with base orbifold $X$. If $M$ is orientable, Theorem~\ref{thm:main} gives $\operatorname{ldim}_{\mathbb R}\pi_1(M)\le10$ for orientable $X$, and Corollary~\ref{cor:nonorientable}(1) gives the same bound for nonorientable $X$. If $M$ is nonorientable, Corollary~\ref{cor:nonorientable}(2) gives the stronger bound~$5$.\qed

\medskip\noindent\textbf{Acknowledgment.}
The author developed the arguments in discussion with ChatGPT and used it to check the proofs and prepare the manuscript. The author takes full responsibility for the contents of this paper.


\begin{thebibliography}{16}
\footnotesize\setlength{\baselineskip}{11.5pt}\setlength{\itemsep}{1.5pt}

\bibitem{AFW}
M. Aschenbrenner, S. Friedl, and H. Wilton,
\emph{$3$-Manifold Groups},
EMS Series of Lectures in Mathematics, European Mathematical Society, 2015.

\bibitem{BKR}
R. \.{I}. Baykur, R. C. Kirby, and D. Ruberman (eds.),
\emph{K3: A New Problem List in Low-Dimensional Topology},
Mathematical Surveys and Monographs 295, American Mathematical Society, 2026.

\bibitem{Button}
J. O. Button,
\emph{A $3$-manifold group which is not four dimensional linear},
J. Pure Appl. Algebra \textbf{218} (2014), 1604--1619.

\bibitem{Hatcher}
A. Hatcher,
\emph{\href{https://pi.math.cornell.edu/~hatcher/3M/3Mfds.pdf}{Notes on Basic $3$-Manifold Topology}},
lecture notes, revised 2023.

\bibitem{Henack}
E. Henack,
\emph{\href{https://d-nb.info/115626443X/34}{Separability Properties and Finite-Sheeted Coverings of Graphs of Groups and $2$-dimensional Orbifolds}},
Ph.D. thesis, University of Kiel, 2018.

\bibitem{Huebschmann}
J. Huebschmann,
\emph{Symplectic and Poisson structures of certain moduli spaces, II: Projective representations of cocompact planar discrete groups},
Duke Math. J. \textbf{80} (1995), 757--770.

\bibitem{Kirby}
R. Kirby,
\emph{Problems in low-dimensional topology},
in Geometric Topology, Part~2 (W. H. Kazez, ed.), AMS/IP Stud. Adv. Math. 2.2, American Mathematical Society and International Press, 1997, 35--473.

\bibitem{Milnor}
J. Milnor,
\emph{On the $3$-dimensional Brieskorn manifolds $M(p,q,r)$},
in Knots, Groups and $3$-Manifolds, Ann. of Math. Stud. 84, Princeton University Press, 1975, 175--225.

\bibitem{Porti}
J. Porti,
\emph{Deforming reducible representations of surface and $2$-orbifold groups},
Geom. Dedicata \textbf{219} (2025), Article~54.

\bibitem{PW}
P. Przytycki and D. T. Wise,
\emph{Mixed $3$-manifolds are virtually special},
J. Amer. Math. Soc. \textbf{31} (2018), 319--347.

\bibitem{Scott}
P. Scott,
\emph{The geometries of $3$-manifolds},
Bull. London Math. Soc. \textbf{15} (1983), 401--487.

\bibitem{Uniform}
{\raggedright\emph{\href{https://hexagonmath.org/2612.04159v1}{Uniform linearity of graph manifold groups}},
Hexagon preprint 2612.04159v1, 2026. \mbox{Contributed by Wenbiao Liu.}\par}

\bibitem{Weibel}
C. A. Weibel,
\emph{An Introduction to Homological Algebra},
Cambridge Studies in Advanced Mathematics 38, Cambridge University Press, 1994.

\bibitem{Weil}
A. Weil,
\emph{Remarks on the cohomology of groups},
Ann. of Math. (2) \textbf{80} (1964), 149--157.

\bibitem{Wise}
D. T. Wise,
\emph{Linearity of graph manifold groups},
\href{https://arxiv.org/abs/2610.13801}{arXiv:2610.13801}, 2026.

\bibitem{WY}
X. Wu and S. Ye,
\emph{$3$-manifold groups are linear},
\href{https://arxiv.org/abs/2610.17608}{arXiv:2610.17608}, 2026.

\end{thebibliography}
\end{document}